\documentclass[12pt,reqno]{amsart}
\usepackage{amsmath}
\usepackage{amssymb}
\usepackage{amstext}
\usepackage{mathrsfs}
\usepackage{a4wide}
\usepackage{graphicx}
\usepackage{bm}
\allowdisplaybreaks \numberwithin{equation}{section}
\usepackage{color}
\usepackage{cases}
\usepackage{tikz}
\usetikzlibrary{arrows.meta,decorations.pathreplacing,calc}
\usepackage[margin=1in]{geometry}
\usepackage{graphicx}
\usepackage{xcolor}
\usepackage{tikz}
\usetikzlibrary{arrows.meta,decorations.markings,calc}
\usepackage{caption}
\definecolor{flowblue}{RGB}{34,94,170}
\definecolor{wallblack}{RGB}{38,42,48}
\definecolor{channelbg}{RGB}{243,247,251}
\definecolor{guidegray}{RGB}{140,148,158}

\tikzset{
	wall/.style={
		draw=wallblack,
		line width=1.15pt
	},
	openedge/.style={
		draw=guidegray,
		line width=0.75pt,
		densely dashed
	},
	rim/.style={
		draw=guidegray,
		line width=0.75pt
	},
	flow/.style={
		draw=flowblue,
		line width=0.95pt,
		-{Latex[length=2.2mm,width=1.5mm]}
	},
	stream/.style={
		draw=flowblue,
		line width=1.05pt,
		postaction={decorate},
		decoration={
			markings,
			mark=at position 0.88 with
			{\arrow{Latex[length=2.0mm,width=1.4mm]}}
		}
	},
	helix/.style={
		draw=flowblue,
		line width=0.95pt,
		postaction={decorate},
		decoration={
			markings,
			mark=at position 0.38 with
			{\arrow{Latex[length=1.8mm,width=1.3mm]}},
			mark=at position 0.78 with
			{\arrow{Latex[length=1.8mm,width=1.3mm]}}
		}
	},
	figlabel/.style={
		font=\small
	},
	paneltitle/.style={
		font=\small
	}
}

\usepackage{hyperref}
\hypersetup{hypertex=true,
	colorlinks=true,
	linkcolor=blue,
	anchorcolor=blue,
	citecolor=blue }

\numberwithin{equation}{section}

\newtheorem{theorem}{Theorem}[section]
\newtheorem{proposition}[theorem]{Proposition}

\newtheorem{lemma}[theorem]{Lemma}

\theoremstyle{definition}

\theoremstyle{remark}
\newtheorem{remark}[theorem]{Remark}

\def\d{\mathrm{d}}

\newcommand{\R}{\mathbb{R}}

\newcommand{\be}{\begin{equation}}
	\newcommand{\ee}{\end{equation}}

\begin{document}

	\title[Rigidity of steady ideal flows with shear boundary conditions]{Rigidity of steady ideal flows with shear boundary conditions}

	\author{Daomin Cao, Boquan Fan, Weicheng Zhan}
	
	\address{Daomin Cao:  State Key Laboratory of Mathematical Sciences, Academy of Mathematics and Systems Science,
		 Chinese Academy of Sciences, Beijing 100190, and University of Chinese Academy of Sciences, Beijing 100049,  P.R. China}
	\email{dmcao@amt.ac.cn}
	\address{Boquan Fan: School of Mathematical Sciences, Shanghai Jiao Tong
		University, 800 Dongchuan Road, Shanghai, P. R. China}
	\email{fanboquan22@mails.ucas.ac.cn}
	\address{Weicheng Zhan: School of Mathematical Sciences, Xiamen University, Xiamen, Fujian, 361005, P. R. China}
	\email{zhanweicheng@amss.ac.cn}

	\begin{abstract}
We study whether shear inflow and outflow determine a steady incompressible ideal flow in a finite channel. In a bounded planar rectangle, we prove that any flow with shear-type boundary data on the left and right boundaries and no interior reversal must itself be a shear flow. We also prove that, in a finite cylinder, any axisymmetric flow with shear-type boundary data on the top and bottom boundaries, no interior reversal, and vanishing swirl on one horizontal cross-section must be a shear flow. Our proof is based on a new variational argument involving a weighted energy functional, which differs substantially from
the existing approaches based on elliptic rigidity or total curvature estimates.

	\bigskip
\noindent\textbf{Keywords:} Steady Euler equations, shear flows,
rigidity, axisymmetric flows, stagnation points.

\bigskip

\noindent\textbf{2020 Mathematics Subject Classification:}
35Q31, 35B06, 35B07, 76B03.
	\end{abstract}

	\maketitle

	\tableofcontents

	\bibliographystyle{plain}

	\section{Introduction}
Shear flows are natural steady states in straight channels: the velocity is parallel to the channel walls and independent of the axial coordinate. In a finite open channel, the inlet and outlet profiles describe the motion of the fluid at the two ends, while the lateral walls impose an impermeability condition. Conservation of mass requires the two end profiles to carry the same total flux. This integral constraint does not, however, require the profiles to coincide pointwise, nor does it determine the velocity distribution in the interior.

The relation between end profiles and internal flow structure is particularly relevant when swirl is present. Zhang, Rusak, and Wang \cite{ZhangRusakWang2019} studied steady axisymmetric flows in a finite straight pipe with prescribed swirling inlet data and a parallel outlet state, including branches of non-columnar flows. They shows that a straight pipe may support nontrivial internal motion even when the flow has a simple structure at its ends, and it highlights the role of swirl in determining the possible steady states.

The above discussion connects inlet and outlet conditions with the rigidity problem of determining when a steady fluid motion inherits the symmetry of its domain; see \cite{ConstantinDrivasGinsberg2021}. In this paper, we consider steady incompressible Euler flows in bounded rectangular domains in the plane and in finite circular cylinders, with particular attention to the roles of axial flow reversal and swirl.

In the two-dimensional case, we consider the bounded rectangular domain
\begin{equation*}
	\Omega_{l,h}=(0,l)\times(0,h).
\end{equation*}
The steady incompressible Euler equations are given by
\begin{equation}\label{2deuler}
	\begin{cases}
		(\mathbf{v}\cdot\nabla)\mathbf{v}+\nabla p=0 & \text{in } \Omega_{l,h},\\
		\nabla\cdot \mathbf{v}=0 & \text{in } \Omega_{l,h},
	\end{cases}
\end{equation}
where $\mathbf{v}(x,y)=(v_1(x,y), v_2(x,y))$ is the velocity field and $p(x,y)$ is the pressure.

In the three-dimensional case , we consider the finite circular cylinder
$$
\mathcal{C}_{R,L}:=\left\{(x,y,z):0\leq r:=\sqrt{x^2+y^2}<R,~0<z<L\right\}
$$
and the axisymmetric flow
$$
\mathbf{v}(r,z)
=
v^r(r,z)\,\mathbf{e}_r
+
v^\theta(r,z)\,\mathbf{e}_\theta
+
v^z(r,z)\,\mathbf{e}_z.
$$
For an axisymmetric flow, the Euler equations take the following form

\begin{equation}\label{3deuler}
	\begin{cases}
		v^r\partial_r v^r+v^z\partial_z v^r-\dfrac{(v^\theta)^2}{r}
		+\partial_r p=0
		& \text{in } \mathcal{C}_{R,L},\\[1ex]
		v^r\partial_r v^\theta+v^z\partial_z v^\theta
		+\dfrac{v^r v^\theta}{r}=0
		& \text{in } \mathcal{C}_{R,L},\\[1ex]
		v^r\partial_r v^z+v^z\partial_z v^z
		+\partial_z p=0
		& \text{in } \mathcal{C}_{R,L},\\[1ex]
		\partial_r v^r+\dfrac{v^r}{r}+\partial_z v^z=0
		& \text{in }\mathcal{C}_{R,L}.
	\end{cases}
\end{equation}

In both settings, we regard the domain as an open channel: in the rectangular case, only the top and bottom sides are physical boundaries, while the left and right ends serve as the inlet and outlet; in the cylindrical case, the lateral surface is the physical boundary, while the top and bottom ends serve as the inlet and outlet. \emph{\textbf{We ask whether a flow that enters the channel as a shear flow, exits as a shear flow, and does not reverse direction in the interior must remain a shear flow throughout the channel}}. This problem can be viewed either as one of inferring the interior flow structure from the inlet and outlet flow data or as one of determining whether forward flows inherit the one-dimensional symmetry of the domain. In this paper, we give affirmative answers to these questions.
	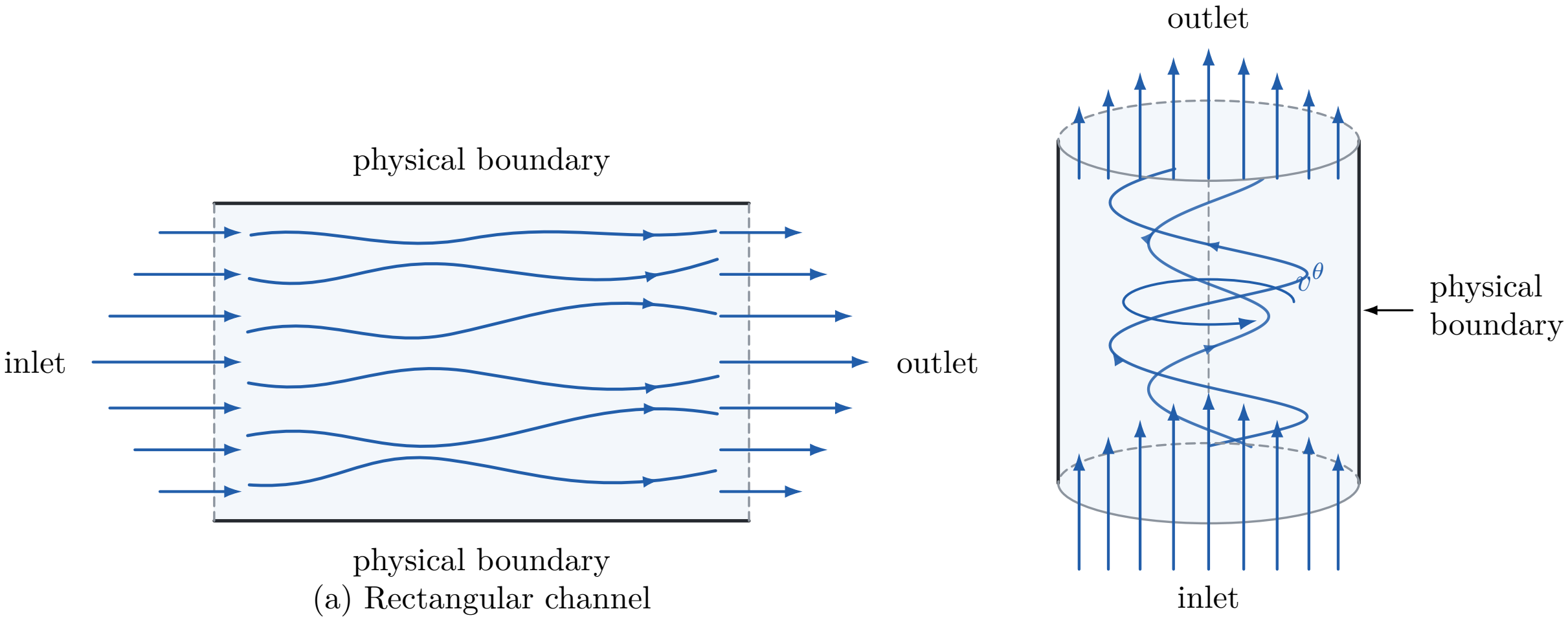
\begin{figure}[htbp]
		\centering
		\resizebox{0.98\textwidth}{!}{%
			\begin{tikzpicture}[
				font=\small,
				line cap=round,
				line join=round
				]
				
				\begin{scope}
					
					\fill[channelbg] (0,0) rectangle (6.4,3.8);
					
					\draw[wall] (0,0) -- (6.4,0);
					\draw[wall] (0,3.8) -- (6.4,3.8);
					
					\draw[openedge] (0,0) -- (0,3.8);
					\draw[openedge] (6.4,0) -- (6.4,3.8);
					
					\foreach \y/\ell in {
						0.35/0.65,
						0.85/0.95,
						1.35/1.25,
						1.90/1.45,
						2.45/1.25,
						2.95/0.95,
						3.45/0.65
					}
					{
						\draw[flow] ({-\ell},\y) -- (0.34,\y);
						
						\draw[flow] (6.06,\y) -- ({6.40+\ell},\y);
					}
					
					\begin{scope}
						\clip (0.03,0.03) rectangle (6.37,3.77);
						
						\draw[stream]
						(0.42,0.43)
						.. controls (1.45,0.36) and (1.74,0.85)
						.. (2.72,0.74)
						.. controls (3.78,0.61) and (4.45,0.26)
						.. (6.00,0.60);
						
						\draw[stream]
						(0.40,1.02)
						.. controls (1.48,1.22) and (1.85,0.78)
						.. (2.92,0.92)
						.. controls (4.00,1.06) and (4.74,1.50)
						.. (6.02,1.28);
						
						\draw[stream]
						(0.41,1.65)
						.. controls (1.47,1.45) and (1.93,1.95)
						.. (3.05,1.79)
						.. controls (4.08,1.63) and (4.74,1.43)
						.. (6.03,1.73);
						
						\draw[stream]
						(0.40,2.26)
						.. controls (1.35,2.50) and (1.92,2.04)
						.. (2.86,2.24)
						.. controls (3.94,2.47) and (4.55,2.78)
						.. (6.00,2.48);
						
						\draw[stream]
						(0.42,2.90)
						.. controls (1.45,2.67) and (1.86,3.20)
						.. (3.02,3.05)
						.. controls (4.10,2.91) and (4.82,2.73)
						.. (6.02,3.13);
						
						\draw[stream]
						(0.44,3.42)
						.. controls (1.35,3.57) and (2.03,3.18)
						.. (3.08,3.38)
						.. controls (4.20,3.58) and (4.91,3.32)
						.. (6.00,3.47);
					\end{scope}
					
					\node[figlabel,above=5pt]
					at (3.2,3.8) {physical boundary};
					
					\node[figlabel,below=5pt]
					at (3.2,0) {physical boundary};
					
					\node[figlabel,anchor=east]
					at (-1.62,1.9) {inlet};
					
					\node[figlabel,anchor=west]
					at (8.02,1.9) {outlet};
					
					\node[paneltitle]
					at (3.2,-0.95) {(a) Rectangular channel};
					
				\end{scope}
				
				\begin{scope}[xshift=9.4cm]
					
					\def\cx{2.5}
					\def\rx{1.8}
					\def\yb{0.45}
					\def\yt{4.55}
					\def\ry{0.48}
					
					\fill[channelbg]
					(0.7,\yb) rectangle (4.3,\yt);
					
					\fill[channelbg]
					(\cx,\yb)
					ellipse[x radius=\rx,y radius=\ry];
					
					\fill[channelbg]
					(\cx,\yt)
					ellipse[x radius=\rx,y radius=\ry];
					
					\draw[
					guidegray,
					densely dashed,
					line width=0.65pt
					]
					(\cx,0.66) -- (\cx,4.35);
					
					\begin{scope}
						\clip (0.72,0.55) rectangle (4.28,4.43);
						
						\draw[helix,opacity=0.92]
						plot[
						domain=0:700,
						samples=180,
						variable=\t
						]
						(
						{\cx+1.18*sin(\t)},
						{0.82+0.00475*\t+0.075*cos(\t)}
						);
						
						\draw[helix,opacity=0.84]
						plot[
						domain=0:650,
						samples=170,
						variable=\t
						]
						(
						{\cx+0.72*sin(\t+135)},
						{0.92+0.00485*\t+0.050*cos(\t+135)}
						);
						
						\draw[flow,line width=0.85pt]
						({\cx+1.02},2.62)
						arc[
						start angle=0,
						end angle=305,
						x radius=1.02,
						y radius=0.27
						];
						
						\node[
						text=flowblue,
						font=\small
						]
						at (3.72,2.92) {$v^{\theta}$};
					\end{scope}
					
					\draw[wall]
					(0.7,\yb) -- (0.7,\yt);
					
					\draw[wall]
					(4.3,\yb) -- (4.3,\yt);
					
					\draw[openedge]
					(4.3,\yt)
					arc[
					start angle=0,
					end angle=180,
					x radius=\rx,
					y radius=\ry
					];
					
					\draw[rim]
					(0.7,\yt)
					arc[
					start angle=180,
					end angle=360,
					x radius=\rx,
					y radius=\ry
					];
					
					\draw[openedge]
					(4.3,\yb)
					arc[
					start angle=0,
					end angle=180,
					x radius=\rx,
					y radius=\ry
					];
					
					\draw[rim]
					(0.7,\yb)
					arc[
					start angle=180,
					end angle=360,
					x radius=\rx,
					y radius=\ry
					];
					
					\foreach \x/\yend in {
						0.95/0.82,
						1.30/1.02,
						1.68/1.22,
						2.08/1.42,
						2.50/1.55,
						2.92/1.42,
						3.32/1.22,
						3.70/1.02,
						4.05/0.82
					}
					{
						\draw[flow]
						(\x,-0.58) -- (\x,\yend);
					}
					
					\foreach \x/\yend in {
						0.95/4.98,
						1.30/5.18,
						1.68/5.38,
						2.08/5.56,
						2.50/5.67,
						2.92/5.56,
						3.32/5.38,
						3.70/5.18,
						4.05/4.98
					}
					{
						\draw[flow]
						(\x,4.10) -- (\x,\yend);
					}
					
					\node[figlabel]
					at (\cx,6.03) {outlet};
					
					\node[figlabel]
					at (\cx,-0.91) {inlet};
					
					\node[
					figlabel,
					align=left,
					anchor=west
					]
					at (5.00,2.55)
					{physical\\boundary};
					
					\draw[
					-{Latex[length=1.8mm,width=1.2mm]},
					line width=0.7pt
					]
					(4.94,2.52) -- (4.34,2.52);
					
					\node[paneltitle]
					at (\cx,-1.43)
					{(b) Finite cylindrical channel};
					
				\end{scope}
				
			\end{tikzpicture}%
		}
		
		\caption{\scriptsize
			Schematic configurations.
			The inlet and outlet profiles are shear flows,
			while no shear structure is assumed in the interior.
			The helical curves in~\textup{(b)} indicate a possible
			nonzero swirl component.
		}
		\label{fig:open-channels}
		
	\end{figure}
\subsection{Main results}
We next present rigidity theorems for planar forward flows and three-dimensional axisymmetric forward flows, as well as an abstract rigidity theorem. These theorems provide an affirmative answer to the aforementioned questions without imposing any additional technical assumptions.

	Our first result concerns the planar rectangle.
	\begin{theorem}\label{thm1}
		Let $l,h>0$. Assume that
	\begin{equation}\label{ros1}
			\mathbf{v}\in C^1(\Omega_{l,h};\R^2)\cap C(\overline{\Omega_{l,h}};\R^2),
		\quad p\in C^1(\Omega_{l,h}),
	\end{equation}
		and suppose that $(\mathbf{v},p)$ solves \eqref{2deuler} in $\Omega_{l,h}$. If
			\begin{align}
				&v_1\geq0\quad\hbox{in }\Omega_{l,h},\label{nr1}\\
			&v_2=0\quad\hbox{on }\partial\Omega_{l,h}\label{shbc},
			\end{align}
		then there exists
		$$
		U\in C^1((0,h))\cap C([0,h]),\quad U\geq0,
		$$
		such that
		$$
		\mathbf{v}(x,y)=(U(y),0)\quad\hbox{in }\overline{\Omega_{l,h}}.
		$$
	\end{theorem}
\begin{remark}
	If a flow enters the channel as a shear flow and exits as a shear flow,
	i.e., $v_2(0,y)=v_2(l,y)=0$, then, together with the slip condition
	on the horizontal walls, we have $v_2=0$ on $\partial\Omega_{l,h}$.
	Hence Theorem~\ref{thm1} gives an affirmative answer to the
	question posed above.
\end{remark}
\begin{remark}
	The following example shows that the condition $v_1\geq0$ in
	Theorem~\ref{thm1} cannot be dropped. Define
	$$
	\eta(t)=
	\begin{cases}
		e^{-1/t}, & t>0,\\
		0, & t\leq0.
	\end{cases}
	$$
	Denote $\delta=\frac18\min\{l,h\}$ and
	$r^2=(x-l/2)^2+(y-h/2)^2$. Define
	$$
	\mathbf v(x,y)=(\eta(\delta-y),0)
	+\eta(\delta^2-r^2)
	\left(-\left(y-\frac h2\right),x-\frac l2\right)
	$$
	and
	$$
	p(x,y)=-\frac12\int_0^{\delta^2-r^2}\eta^2(s)\,\mathrm ds.
	$$
	Note that the supports of the two terms in $\mathbf v$ are disjoint.
	Direct computation shows that $(\mathbf v,p)$ is a smooth solution
	of the steady Euler equations in $\Omega_{l,h}$ and satisfies
	$v_2=0$ on $\partial\Omega_{l,h}$. Moreover,
	$$
	\mathbf v(0,y)=\mathbf v(l,y)=(\eta(\delta-y),0).
	$$
	However, $v_1$ changes sign in $\Omega_{l,h}$ and
	$v_2\not\equiv0$. Hence $\mathbf v$ is not a shear flow.
	This example implies that the condition $v_1\geq0$ in
	$\Omega_{l,h}$ cannot be replaced by $v_1\geq0$ on the inlet
	and outlet.
\end{remark}
\begin{remark}
	Under the stronger assumption $\mathbf v\in C^1(\overline{\Omega_{l,h}})$, the conclusion of Theorem~\ref{thm1} also follows from the strip rigidity result of Gui, Xie and Xu \cite{GuiXieXu2026}(see also \cite{GuiWangXuYang2026}). Indeed, successive even reflections of $v_1$ and odd reflections of $v_2$ across $x=0$ and $x=l$ extend the velocity to a bounded periodic steady flow in $\mathbb R\times(0,h)$. The extended flow satisfies the slip boundary condition and preserves $v_1\geq0$, so their flow-angle criterion applies.
	
	The local $H^1$ regularity up to the boundary required in their result ensures local finiteness of the total curvature, since its density satisfies
	$$
	\frac{|v_1\nabla v_2-v_2\nabla v_1|^2}{|\mathbf v|^2}
	\leq |\nabla\mathbf v|^2
	\quad\text{on }\{|\mathbf v|>0\}.
	$$
	Here the density is set equal to zero on the stagnation set. Theorem~\ref{thm1} only assumes $\mathbf v\in C^1(\Omega_{l,h})\cap C(\overline{\Omega_{l,h}})$, without imposing such integrability near the boundary. Our proof therefore establishes shear rigidity without any a priori assumption of locally finite total curvature up to the boundary.
\end{remark}
\begin{remark}
	We note that similar rigidity phenomena have been observed
	for semilinear elliptic equations; see, e.g., Brock~\cite{Brock2000}.
	However, in our setting, Euler flows have more degrees of freedom,
	and thus the problem cannot be directly reduced to a semilinear
	elliptic equation.
\end{remark}
Our second result concerns the 3D cylinder.
\begin{theorem}\label{thm2}
	Let $R,L>0$. Assume that
\begin{equation}\label{ros2}
		\mathbf{v}\in C^1(\mathcal{C}_{R,L};\R^3)\cap C(\overline{\mathcal{C}_{R,L}};\R^3),
	\quad
	p\in C^1(\mathcal{C}_{R,L})\cap C(\overline{\mathcal{C}_{R,L}}),
\end{equation}
	and suppose that $(\mathbf{v},p)$ solves \eqref{3deuler} in $\mathcal{C}_{R,L}$. Assume that $v$ is axisymmetric and
	\begin{equation}\label{nr2}
		v^z\geq0\quad\hbox{in }\mathcal{C}_{R,L}.
	\end{equation}
	On the lateral wall and on the two end disks, assume
	\begin{align}
		v^r(R,z)&=0 &&(0\leq z\leq L),\label{shbc2}\\
		v^r(r,0)&=v^r(r,L)=0 &&(0\leq r\leq R).\label{shbc22}
	\end{align}
	Assume, in addition, that there is a number $z_*\in[0,L]$ such that
	\begin{equation}\label{vos}
		v^\theta(r,z_*)=0\quad(0\leq r\leq R).
	\end{equation}
	Then there exists
$$
	V\in C^1([0,R))\cap C([0,R]),\quad V\geq0,
$$
	such that
	\begin{equation*}
		\mathbf{v}(r,z)=V(r)e_z\quad (0\leq r\leq R,\ 0\leq z\leq L).
	\end{equation*}
	Moreover, $V'(0)=0$.
\end{theorem}
\begin{remark}
	If a flow enters the cylinder as a shear flow and exits as a shear flow,i.e., $v^r(r,0)=v^r(r,L)=v^\theta(r,0)=v^\theta(r,L)=0$, then \eqref{vos} holds. Hence Theorem \ref{thm2}  gives an affirmative answer to the question proposed before.
\end{remark}
\begin{remark}
	Assumption \eqref{vos} is imposed on only one horizontal cross-section, which may be an end disk or an interior section. Theorem~\ref{thm2} implies the swirl to vanish throughout the cylinder, including on the set $\{v^r=v^z=0\}$, where the transport equation for $rv^\theta$ is degenerate. This assumption cannot be replaced by strict positivity of the axial velocity and matching inlet and outlet profiles. Indeed, Proposition~\ref{swirlexample} implies smooth axisymmetric flows satisfying the radial boundary conditions, with $v^z>0$ and $\mathbf v(r,0)=\mathbf v(r,L)$, but with $v^r\not\equiv0$ in the interior. Thus matching end profiles with nonzero swirl can still support nontrivial radial motion inside the cylinder.
\end{remark}

In order to prove Theorems \ref{thm1} and \ref{thm2}, we develop a unified abstract rigidity framework. We believe that this framework is of independent interest. In the following, we denote $\mathcal{L}_a:=\partial^2_y+a(y)\partial^2_x$ for some function $a$.
\begin{theorem}\label{abstract}
	For fixed $L,Y>0$, let $\mathcal{R}=(0,L)\times(0,Y)$ and $a\in C^1((0,Y])$ satisfy
\begin{equation}\label{asa}
	\begin{cases}
	a(y)>0,\ a'(y)\leq0,\\
	a(y)+ya'(y)\geq0.
\end{cases}
\end{equation}
	Suppose that
$
	\Psi\in C^2(\mathcal{R})\cap C^1(\overline{\mathcal{R}})$,
$	B,G\in C^1(\mathcal{R})\cap C(\overline{\mathcal{R}}),
$
	and that the functions $\sqrt a\,\Psi_x$ and $\sqrt a\,G$ have continuous extensions to $\overline{\mathcal{R}}$. Assume, for some $Q\ge0$,
\begin{equation}
	\begin{cases}
			\Psi_y\geq0\quad\text{in }\mathcal{R},\\
			\Psi(x,0)=0,\quad\Psi(x,Y)=Q\quad(0\le x\le L)\\
				\sqrt a\,\Psi_x=0\quad\text{on }\{0,L\}\times[0,Y].
	\end{cases}
\end{equation}
Furthermore, assume that $(\Psi,B,G)$ satisfies the following system
\begin{equation}\label{dsys}
	\begin{cases}
		\Psi_yG_x-\Psi_xG_y=0\quad\text{in }\mathcal{R},\\
	\nabla B=(\mathcal{L}_a\Psi)\nabla\Psi+a(y)G\nabla G
	\quad\text{in }\mathcal{R},
	\end{cases}
\end{equation}
	and that, for some $x_*\in[0,L]$,
	\begin{equation}\label{vanofG}
		G(x_*,y)=0\quad(0\le y\le Y).
	\end{equation}
	Then
	\begin{equation}\label{abstractconclusion}
		\Psi_x\equiv0,\quad a'(y)G^2\equiv0\quad\text{in }\mathcal{R}.
	\end{equation}
	In particular, if $a'<0$ on $(0,Y)$, then $G\equiv0$ on $\overline{\mathcal{R}}$.
\end{theorem}
\begin{remark}
	Theorem~\ref{abstract} can also be applied to the steady lake equations. Let $D=(0,L)\times(0,H)$ and
	$b\in C^2([0,H])$ satisfy $b>0$, $b'\geq0$ and $b''\leq0$.
	Suppose that $\mathbf u,p\in C^1(D)\cap C(\overline D)$ solve
	$$
	(\mathbf u\cdot\nabla)\mathbf u+\nabla p=0,\qquad
	\nabla\cdot(b(s)\mathbf u)=0
	\quad\text{in }D.
	$$
	If $u_1\geq0$ in $D$ and $u_2=0$ on $\partial D$, then
	$\mathbf u(x,s)=(U(s),0)$ for some nonnegative function $U$.
	
	In fact, define the stream function $\psi$ by
	$\psi_x=-bu_2$ and $\psi_s=bu_1$, and make the change of variables
	$$
	y=\int_0^s b(\tau)\,\mathrm d\tau,\quad
	\Psi(x,y)=\psi(x,s(y)).
	$$
	Take $a(y)=b(s(y))^{-2}$, $G=0$ and $B=p+|\mathbf u|^2/2$.
	Direct computation implies
	$$
	\Psi_y=u_1,\qquad
	\sqrt a\,\Psi_x=-u_2,\qquad
	\nabla B=(\mathcal L_a\Psi)\nabla\Psi.
	$$
	The assumptions on $b$ imply that $a$ satisfies \eqref{asa}.
	The regularity and boundary conditions required in
	Theorem~\ref{abstract} follow from those of $(\mathbf u,p)$.
	Hence $\Psi_x\equiv0$ and $u_2\equiv0$. The equation
	$\nabla\cdot(b\mathbf u)=0$ then implies that $\partial_xu_1\equiv0$.
\end{remark}
\subsection{Related work}
The rigidity of two-dimensional steady Euler flows has been studied under various assumptions on the velocity and the geometry of the streamlines. Kalisch \cite{Kalisch2012} proved the rigidity of shear flows
in periodic channels under the assumption that the horizontal
velocity does not vanish. Hamel and Nadirashvili \cite{HamelNadirashvili2017,HamelNadirashvili2019} proved the  rigidity of shear flow in strips and in the whole plane under uniform non-stagnation assumptions, with an additional boundedness assumption in the whole plane. They also studied circular flows in annular domains and related free boundary problems \cite{HamelNadirashvili2023}. Constantin, Drivas and Ginsberg \cite{ConstantinDrivasGinsberg2021} proved that two-dimensional Arnol'd-stable flows are shear flows in flat periodic channels and circular flows in disks and annuli, and constructed nearby steady flows on perturbed domains under suitable nondegeneracy assumptions. Gui, Xie and Xu \cite{GuiXieXu2026} classified bounded steady flows by the set of flow angles. Drivas and Nualart \cite{DrivasNualart2026} proved that laminar flows in periodic channels and annuli must be parallel or circular. Gui, Xie and Xu \cite{GuiXieXu2026Selection} proved that
every non-shear steady Euler flow in a periodic strip
possesses a contractible closed streamline.
Huang, Xie and Zhang \cite{HuangXieZhang2026} established
rigidity for analytic steady flows in an infinite channel
for a dense family of prescribed analytic shear profiles
at infinity.
Further rigidity results under weaker regularity assumptions
were obtained in \cite{GuiLiXieXu2026}.

Several works allow stagnation points under additional assumptions. Li, L\"u, Shahgholian and Xie \cite{LiLuShahgholianXie2026} studied existence, uniqueness and the boundary of the stagnation set in an infinitely long nozzle with prescribed upstream shear data. Wang and Zhan \cite{WangZhan2023} obtained circular-flow rigidity with conditions on the stagnation set. Cao, Fan and Zhan \cite{CaoFanZhan2024} studied free boundary problems in exterior domains. For finite-energy planar flows, De Regibus, Esposito and Ruiz \cite{DeRegibusEspositoRuiz2026} studied the relation between the stagnation set, the semilinear equation for the stream function and radial symmetry. Elgindi, Huang, Said and Xie \cite{ElgindiHuangSaidXie2024} showed that, in bounded analytic simply connected domains, the stream function of an analytic steady flow is either radial or satisfies a global semilinear elliptic equation. De Regibus and Ruiz \cite{DeRegibusRuiz2025} constructed
bounded non-shear steady flows without stagnation points
in strips, half-planes and the whole plane, showing the
necessity of the uniform non-stagnation assumption in
the results of Hamel and Nadirashvili.
For the existence of non-shear steady flows with finite
total curvature, we refer to \cite{GuiRuizXieXu2026}. For further rigidity  results concerning circular
flows and uniformly rotating solutions, we refer to
\cite{CaoFanLi2025,FanWangXieZhan2026,FanWangZhan2024,
	FanWangZhan2025,Fraenkel2000,GomezSerranoParkShiYao2021,
	GomezSerranoParkShiYao2021Sheets,Hmidi2015,
	HmidiMateuVerdera2015,Huang2025,Ruiz2023,WangZuo2021}.

The local structure of steady flows has also been studied. Choffrut and \v{S}ver\'ak \cite{ChoffrutSverak2012} described the local structure of the set of steady solutions under nondegeneracy assumptions. Lin and Zeng \cite{LinZeng2011} showed that rigidity near Couette flow depends on the regularity of the vorticity. Castro and Lear \cite{CastroLear2023} constructed smooth traveling waves close to Couette flow in lower Sobolev norms of the vorticity. Coti Zelati, Elgindi and Widmayer \cite{CotiZelatiElgindiWidmayer2023} studied rigidity and the existence of non-shear steady flows near the Kolmogorov and Poiseuille flows. Franzoi, Masmoudi and Montalto \cite{FranzoiMasmoudiMontalto2024} constructed spatially quasi-periodic steady flows close to Couette flow.

In three dimensions, the hypotheses on the swirl and on the behavior at infinity are important for rigidity. Jiu and Xin \cite{JiuXin2009} obtained a Liouville theorem for finite-energy axisymmetric flows without swirl in the whole space under uniform far-field conditions. Nadirashvili \cite{Nadirashvili2014Beltrami} proved that finite-energy Beltrami flows in the whole space must vanish, and Chae and Constantin \cite{ChaeConstantin2015} gave further proofs and related results. Rigidity for suitable axisymmetric flows in hollow cylinders was also studied in \cite{ConstantinDrivasGinsberg2021}. Peralta-Salas and Slobodeanu \cite{PeraltaSalasSlobodeanu2026} proved axisymmetry for analytic localizable steady flows tangent to the boundary of a smooth bounded domain, when each boundary component is a regular level of the Bernoulli function.

Related rigidity results have also been established for
potential flows, hydrostatic Euler flows and pressureless
Euler flows; see, e.g.,
\cite{HamelKarakhanyan2025,LeungWongXie2024,Tione2026}.

In this paper, we consider finite channels and prescribe data at the two ends. Our assumptions allow the velocity in the axial direction to vanish in the interior. The proofs of the planar and axisymmetric results are based on the abstract rigidity theorem stated above. In the axisymmetric case, the example in Section~\ref{s5} shows the role of the vanishing-swirl assumption: it has strictly positive axial velocity and the same velocity profiles at the two ends, but it is not a shear flow.

\subsection{Outline of the proof}
We give the main steps in the proof of  Theorem \ref{thm1}, Theorem \ref{thm2} and Theorem~\ref{abstract}. The Step 1-4 are designed for the proof of Theorem \ref{abstract}, the Step 5 for the proof the Theorem \ref{thm1} and Theorem \ref{thm2} by applying Theorem \ref{abstract}.

\medskip
\noindent\textit{Step 1. A continuous first integral.}
\smallskip

Monotonicity and the boundary values of the streamfunction make every intermediate level set connected. The transport equation propagates the vanishing condition on $G$ away from the critical set, and the differential system implies $a'G^2=0$. The modified Bernoulli function $\widetilde B=B-aG^2/2$ is then constant on each level set. Hence $\widetilde B=\beta(\Psi)$ for a continuous function $\beta$. 

\medskip
\noindent\textit{Step 2. Comparison with horizontal levels.}
\smallskip

We regularize $\Psi$ by $\Psi_\varepsilon=\Psi+\varepsilon y$ and write its levels as $y=h_\varepsilon(x,t)$. Let $H_\varepsilon(t)$ be the average of $h_\varepsilon(x,t)$ over $x$. We consider the weighted Dirichlet energy
$$
\mathcal E_a(W)=\frac12\int_{\mathcal R}
\left(W_y^2+a(y)W_x^2\right)\,\mathrm dx\,\mathrm dy
$$
and move the level graphs toward their horizontal averages through the deformation $h_\varepsilon+s(H_\varepsilon-h_\varepsilon)$. After writing the energy in inverse coordinates, we denote its derivative at $s=0$ along this deformation by $A_\varepsilon$. Thus $A_\varepsilon$ describes the initial change of energy as the levels are flattened. The assumptions on $a$ imply
$$
0\leq D_\varepsilon\leq-A_\varepsilon,
$$
where $D_\varepsilon$, defined in \eqref{D}, is a nonnegative weighted integral of $|\partial_xh_\varepsilon|^2$. Since $\partial_xh_\varepsilon$ is the slope of a level graph, this quantity measures the departure of the levels from horizontal lines. The remaining task is to prove $A_\varepsilon\to0$ and obtain an estimate that recovers $\Psi_x=0$ from $D_\varepsilon\to0$.

\medskip
\noindent\textit{Step 3. Vanishing of the averaging variation.}
\smallskip

We evaluate the same first variation using the momentum identity. Its Bernoulli term contains a factor with zero horizontal mean, so only the variation of $\beta$ along a regularized level contributes. The oscillation of $\Psi$ on each regularized level tends to zero, so the continuity of $\beta$ makes this contribution vanish. The remaining regularization error is controlled by the boundedness of $H_\varepsilon$ and the integrability of $a\Psi_x^2$. Thus $A_\varepsilon\to0$ and consequently $D_\varepsilon\to0$.

\medskip
\noindent\textit{Step 4. Recovery of rigidity.}
\smallskip

Returning to the original coordinates, the bound $H_\varepsilon(t)\geq t/M$, where $M=1+\|\Psi_y\|_\infty$, implies
\begin{equation*}
	D_\varepsilon\geq\frac12\int_{\mathcal R}
	\left(a(y)+ya'(y)-\frac{a'(y)\Psi(x,y)}{M}\right)\Psi_x^2\ \d x\d y.
\end{equation*}
This lower bound is independent of $\varepsilon$. Its weight is positive wherever $\Psi>0$, so the vanishing of $D_\varepsilon$ implies $\Psi_x=0$ there. On $\{\Psi=0\}$, the same conclusion follows because $\Psi$ attains its minimum.

\medskip
\noindent\textit{Step 5. Apply to the case of two dimension and three dimension.}
\smallskip

For the planar application, the main point is to obtain the boundary continuity of $B$, since it is not assumed for $p$. We write $B=\beta(\psi)$ on intermediate levels and $|\mathbf v|^2/2=k(x,\psi)$ with continuous $k$. The vertical momentum equation implies $\beta(t)=l^{-1}\int_0^l k(x,t)\,\mathrm dx+c$, which provides the required continuous extension. We then apply the abstract theorem with $\Psi=\psi$, $a=1$ and $G=0$. For axisymmetric flows, the variables $x=z$, $y=r^2/2$ give $a(y)=1/(2y)$ and $G=rv^\theta$. The theorem yields $\Psi_x=0$ and, since $a'<0$ in the latter case, also $G=0$. Incompressibility then implies the required shear flows.

\subsection{Organization of the paper}

The rest of this paper is organized as follows. In Section~2,
we prove the abstract rigidity theorem, Theorem~\ref{abstract}.
In Sections~3 and~4, we apply this theorem to the planar and
axisymmetric cases, respectively, and prove Theorems~\ref{thm1}
and~\ref{thm2}. In Section~5, we construct a non-shear axisymmetric
flow with nonzero swirl, showing that the vanishing-swirl
assumption in Theorem~\ref{thm2} cannot be dropped.
	\section{The proof of  the abstract rigidity Theorem }\label{s2}
Throughout this section, we assume the hypotheses of Theorem \ref{abstract}.
\subsection{Connectedness of the level sets of streamfunction}
We begin with a consequence of the properties of the streamfunction $\Psi$. 
\begin{lemma}\label{connect}
	Assume that $Q>0$. For every $t\in(0,Q)$, the level sets
	\begin{equation*}
		E_t:=\left\{(x,y)\in\overline{\mathcal{R}}:\Psi(x,y)=t\right\}
	\end{equation*}
and $E_t^\circ:=E_t\cap\mathcal{R}$ are connected.
\end{lemma}
\begin{proof}
For any $x\in[0,L]$, it follows from the continuity of $y\mapsto \Psi(x,y)$ , $\Psi(x,0)=0$ and $\Psi(x,Y)=Q$ that for $t\in(0,Q)$, the level set $E_t$ is nonempty and compact. Denote by $\pi$ the projection $(x,y)\mapsto x$, then $\pi\big|_{E_t}$ is surjective from $E_t$ to $[0,L]$ and $\pi^{-1}(x)$ is a single point or a closed interval since $\Psi_y\geq 0$ . A standard topological argument implies that $E_t$ is connected. The connectedness of $E_t^\circ$ follows from rewriting $E_t^\circ$ as
\begin{equation*}
	E^\circ_t=\bigcup_{n=1}^\infty E_t\cap\left([\frac{1}{n},L-\frac{1}{n}]\times(0,Y)\right).
\end{equation*}	
The proof of the lemma is completed.
\end{proof}
The first equation in \eqref{dsys} implies that $\nabla\Psi$ and $\nabla G$ are parallel, which, together with the vanishing condition \eqref{vanofG}, shows that $G$ vanishes at every point where $\nabla\Psi\neq 0$. In fact, we have
\begin{proposition}\label{prop111}
	One has
	\begin{equation}\label{baohan}
		\left\{(x,y)\in\mathcal{R}:G(x,y)\neq 0\right\}\subset\left\{(x,y)\in\mathcal{R}:\nabla\Psi(x,y)=0\right\}
	\end{equation}
and 
\begin{equation}\label{vanofa'G2}
	a'(y)G^2(x,y)\equiv0. 
\end{equation}
Moreover, the function $\widetilde B:=B-aG^2/2$ satisfies
\begin{equation}\label{nbB}
	\nabla\widetilde{B}=(\mathcal{L}_a\Psi)\nabla\Psi.
\end{equation}
\end{proposition}
\begin{proof}
	Assume $Q>0$. If $t\in(0,Q)$ is a regular value of $\Psi$, then $E^\circ_t$ is a $C^2$ connected 1-manifold. It follows from the first equation in \eqref{dsys} that $G$ is constant on $E^\circ_t$, which is denoted by $A$.
	
	If $x_*\in(0,L)$, the line $x=x_*$  intersects with $E^\circ_t$. Recall that $G$ is a constant $A$ on $E^\circ_t$ and $G(x_*,\cdot)\equiv0$, hence $G\equiv A=0$ on $E^\circ_t$. If $x_*\in \left\{0,L\right\}$, taking $\left\{x_n\right\}\subset (0,L)$ such that $x_n\to x_*$. For each $n$, taking $y_n\in(0,Y)$ such that $\Psi(x_n,y_n)=t$. After passing to a subsequence, we may assume that $y_n\to y_0\in[0,Y]$. Taking $n\to\infty$ in $G(x_n,y_n)=A$ provide that $G(x_*,y_0)=A$, and hence $A=0$.  In conclusion, we have proven that $G=0$ on $E^\circ_t$ for regular value $t\in (0,Y)$.
	
	Given any $X\in\mathcal{R}$ such that $\nabla\Psi(X)\neq0$. Denote $t_0=\Psi(X)\in(0,Q)$, and let $\left\{t_n\right\}$ be a sequence of regular values such that $t_n\to t_0$. By implicity function theorem, there exists $\left\{X_n\right\}$ such that $X_n\to X$ and $\Psi(X_n)=t_n$, that is $X_n\in E^\circ_{t_n}$. Hence $G(X_n)=0$, by taking $n\to\infty$, we get $G(X)=0$. Hence \eqref{baohan} holds.
	
	The definition of $\widetilde{B}$ and the second equation in \eqref{dsys} implies
	\begin{equation}\label{doGG}
		\nabla\widetilde{B}=(\mathcal{L}_a\Psi)\nabla\Psi-\frac{a'(y)}{2}G^2e_y,
	\end{equation}
where $e_y=(0,1)$. On the open set $O=\left\{G\neq 0\right\}$, by \eqref{baohan}, \eqref{doGG} becomes
\begin{equation}\label{nblaBB}
	\partial_x\widetilde{B}=0,\quad\partial_y\widetilde{B}=-\frac{a'(y)}{2}G^2.
\end{equation}
On every rectangle contained in $O$, the first identity in \eqref{nblaBB} implies that $\widetilde{B}$ is independent of $x$. The second one then implies that $\partial_x(a'(y)G^2)=0$. On the other hand, on $O^c=\left\{G=0\right\}$, we have
\begin{equation*}
	\partial_x(a'(y)G^2(x,y))=2a'(y)G(x,y)\partial_xG(x,y)=0.
\end{equation*}
This implies that for each $y\in(0,Y)$, $a'(y)G^2(x,y)$ is independent of $x$ and hence $a'(y)G^2(x,y)=a'(y)G^2(x_*,y)=0$, that is \eqref{vanofa'G2}. \eqref{nbB} is obvious. The proof of the Proposition is completed.
\end{proof}
If $Q=0$, then $\Psi\equiv0$ and $\Psi_x=0$. $a'(y)G^2=0$ follows form \eqref{doGG}. Hence, we assume $Q>0$ for the rest of this section.

\subsection{The first integral and the momentum identity}
The next proposition provides all information from \eqref{nbB} needed for the averaging argument. More precisely, we prove that $\widetilde{B}$ and $\Psi$ are functional dependent. From now on, denote
\begin{equation*}
	 P(x,y):=\widetilde{B}(x,y)-\frac{\Psi_y^2+a(y)\Psi_x^2}{2}.
\end{equation*}
\begin{proposition}
	There exists a function $\beta\in C([0,Q])$ such that
	\begin{equation}\label{funde}
		\widetilde{B}(x,y)=\beta(\Psi(x,y))\quad\text{for all}\ (x,y)\in \overline{\mathcal{R}}.
	\end{equation}
Moreover, the following equation holds
\begin{equation}\label{key eq11}
	-\partial_x(a(y)\Psi_x\Psi_y)+\partial_y(a\Psi_x^2+P)=\frac{a'(y)}{2}\Psi_x^2.
\end{equation}
\end{proposition}
\begin{proof}
For every $x\in[0,L]$ and every $t\in[0,Q]$, the set
\begin{equation*}
	I_t(x):=\left\{y\in[0,Y]:\Psi(x,y)=t\right\}
\end{equation*}
is a single point or an closed interval. We claim that $\widetilde{B}(x,y)$ is constant on $y\in I_t(x)$  for all fixed $x\in(0,L)$. In fact, $\Psi_y(x,\cdot)=0$ on $I_t(x)$ and \eqref{nbB} implies that $\widetilde{B}(x,\cdot)$ is a constant on $I_t(x)$.

We may therefore define
\begin{equation*}
	b(x,t)=\widetilde{B}(x,y)\text{ for any }y\in I_t(x).
\end{equation*}
The function $b$ is continuous on $(0,L)\times[0,Q]$. To see this, taking any $(x_n,t_n)\in (0,L)\times[0,Q]$ such that $(x_n,t_n)\to (x,t)\in (0,L)\times[0,Q]$ and choose any $y_n\in I_{t_n}(x_n)$. Note that every convergent subsequence of $\{y_n\}$ has a limit  $y_0\in I_t(x)$, and hence as $n\to\infty$,
\begin{equation*}
	b(x_n,t_n)=\widetilde{B}(x_n,y_n)\to\widetilde{B}(x,y_0)=b(x,t).
\end{equation*}
Since the limit above does not depend on the choice of subsequence, the function $b$ is continuous.

For any regular $t\in (0,Q)$, Lemma \ref{connect} and \eqref{nbB} imply $\widetilde{B}$ is a constant on $E^\circ_t$, that is, $b(x,t)$ does not depend on $x\in(0,L)$. For general $t\in(0,Q)$, choose regular values $t_n\in(0,Q)$ such that $t_n\to t$. For any $x_1,x_2\in(0,L)$, taking $y_1\in I_{t_n}(x_1)$ and $y_2\in I_{t_n}(x_2)$, we have 
\begin{equation*}
	b(x_1,t_n)=\widetilde{B}(x_1,y_1)=\widetilde{B}(x_2,y_2)=b(x_2,t_n).
\end{equation*}
Taking $n\to\infty$ and using the continuity of $b$, we have $b(x_1,t)=b(x_2,t)$. Hence, for any $t\in(0,Q)$, the function $b(\cdot,t)$ is a constant. It follows from continuity that this is also true for $t=0,Q$. Fix a $x_0\in(0,L)$ and define $\beta(t)=b(x_0,t)\in C([0,Q])$, then for any $(x,y)\in(0,L)\times (0,Y)$
\begin{equation*}
	\widetilde{B}(x,y)=b(x,\Psi(x,y))=\beta(\Psi(x,y)).
\end{equation*}
It follows from the continuity of $\widetilde{B}$, $\beta$ and $\Psi$ that the above identity holds in $\overline{\mathcal{R}}.$

For \eqref{key eq11}, using \eqref{nbB}, we have
\begin{equation*}
\begin{aligned}
		P_y&=(\mathcal{L}_a\Psi)\Psi_y-\Psi_y\Psi_{yy}-\frac{a'(y)}{2}\Psi_x^2-a(y)\Psi_x\Psi_{xy}\\
		&=a(y)\Psi_y\Psi_{xx}-a(y)\Psi_x\Psi_{xy}-\frac{a'(y)}{2}\Psi_x^2.
\end{aligned}
\end{equation*}
Hence
\begin{equation*}
	\begin{aligned}
	-\partial_x(a(y)\Psi_x\Psi_y)+\partial_y(a(y)\Psi_x^2+P)&=-a(y)\Psi_{xy}\Psi_x-a(y)\Psi_y\Psi_{xx}+a'(y)\Psi_x^2+2a\Psi_x\Psi_{xy}+P_y\\
	&=a(y)\Psi_x(\Psi_{xy}-\Psi_{yx})+\frac{a'(y)}{2}\Psi_x^2\\
	&=\frac{a'(y)}{2}\Psi_x^2.
	\end{aligned}
\end{equation*}
The proof of the Proposition is completed.
\end{proof}
\medskip
We briefly outline the subsequent proof in the case $\Psi_y>0$
to explain why the stream function needs to be regularized in
the next subsection.
Define the weighted energy
$$
\mathcal E_a(W):=\frac12\int_{\mathcal R}
\left(W_y^2+a(y)W_x^2\right)\,\d x\d y.
$$
Assume that
$\Psi_y>0$ on $\overline{\mathcal R}$.
Let $\mathcal C=(0,L)\times(0,Q)$, and let $y=h(x,t)$ be the inverse
of $t=\Psi(x,y)$.
The change of variables $y=h(x,t)$ implies that
$$
\mathcal E_a(\Psi)
=\frac12\int_{\mathcal C}
\frac{1+a(h)h_x^2}{h_t}\,\d x \d t.
$$
Since $\Psi_x=0$ is equivalent to $h_x=0$, we compare $h$ with
its horizontal average by setting
$$
H(t)=\frac1L\int_0^Lh(x,t)\,\d x, \quad h_s=h+s(H-h).
$$
Denote by $A$ the first variation of $\mathcal E_a$ along
$h_s$ at $s=0$.
The momentum identity \eqref{key eq11} and the first integral
\eqref{funde} imply
\begin{equation*}
	\begin{aligned}
		A
		&=-\int_{\mathcal R}
		\widetilde B\,\partial_y\left(H(\Psi)-y\right)\,\d x\d y\\
		&=-\int_0^Q\beta(t)
		\left(LH'(t)-\int_0^Lh_t(x,t)\,\d x\right)\,\d t
		=0.
	\end{aligned}
\end{equation*}
On the other hand, differentiating the energy and using that
$H'$ is the horizontal average of $h_t$, we obtain
$$
0\leq\frac12\int_{\mathcal R}
\left(a(y)+ya'(y)-a'(y)H(\Psi(x,y))\right)
\Psi_x^2\,\d x\d y
\leq-A=0.
$$
Hence $\Psi_x\equiv0$.

In the general case, $\Psi_y$ may vanish, so the inverse change
of variables above need not be available.
We therefore use regularization to carry out this argument
and control the resulting error terms.
\begin{remark}
	The above argument only outlines the proof in the case $\Psi_y>0$.
	Some details have been omitted here and will be given in the proof
	of the general case below.
\end{remark}
\subsection{The regularized inverse and its horizontal average}
We now give the proof when $\Psi_y$ may vanish.
For any $\varepsilon\in(0,1)$, define
\begin{equation}
		\begin{cases}
		\Psi_\varepsilon(x,y):=\Psi(x,y)+\varepsilon y,\\
     	Q_\varepsilon:=Q+\varepsilon Y,\\
		\mathcal{C}_\varepsilon:=(0,L)\times(0,Q_\varepsilon),\\
		M:=1+\Vert\Psi_y\Vert_\infty.
	\end{cases}
\end{equation}
Since $\partial_y\Psi_\varepsilon=\partial_y\Psi+\varepsilon\in(\varepsilon,M)$, for any $x\in[0,L]$ the function $y\mapsto\Psi_\varepsilon(x,y)$ has a inverse. Denote the inverse by $y=h_\varepsilon(x,t)$, then $h_\varepsilon\in C^1(\overline{\mathcal{C}_\varepsilon})$ and satisfies
\begin{equation*}
	\Psi_\varepsilon(x,h_\varepsilon(x,t))=t.
\end{equation*}
Denote $\rho:=\partial_xh_\varepsilon$ and $\sigma:=\partial_th_\varepsilon$. Differetiating above equation yields
\begin{equation*}
	\begin{cases}
		\rho(x,t)=-\frac{\Psi_x(x,h_\varepsilon(x,t))}{\Psi_y(x,h_\varepsilon(x,t))+\varepsilon}\\
		\sigma(x,t)=\frac{1}{\Psi_y(x,h_\varepsilon(x,t))+\varepsilon}.
	\end{cases}
\end{equation*}
Moreover, it is clear that $h_\varepsilon(x,0)=0$ and $h_\varepsilon(x,Q_\varepsilon)=Y$.

Define the horizontal average of $h_\varepsilon$ by
\begin{equation*}
	H_\varepsilon(t)=\frac{1}{L}\int_{0}^{L}h_\varepsilon(x,t)\ \d x.
\end{equation*}
Denote $m_\varepsilon(t):=H'_\varepsilon(t)$ and $\eta_\varepsilon(x,t):=H_\varepsilon(t)-h_\varepsilon(x,t)$. It is easy to verify that
\begin{equation*}
	\begin{cases}
		\partial_x\eta_\varepsilon=-\rho,\\
		\partial_t\eta_\varepsilon=m_\varepsilon-\sigma,\\
		\eta_\varepsilon(x,0)=\eta_\varepsilon(x,Q_\varepsilon)=0,\\
		\int_{0}^{L}\eta_\varepsilon(x,t)\ \d x=0.
	\end{cases}
\end{equation*}
It will also be useful to rewrite $\eta_\varepsilon$ in the original $(x,y)$-coordinates, i.e., denote
\begin{equation*}
	\xi_\varepsilon(x,y):=\eta_\varepsilon(x,\Psi_\varepsilon(x,y))=H_\varepsilon(\Psi_\varepsilon(x,y))-y.
\end{equation*}
Direct computation shows that 
\begin{equation}\label{doxi}
	\begin{cases}
		\partial_x\xi_\varepsilon=m_\varepsilon(\Psi_\varepsilon)\Psi_x,\\
		\partial_y\xi_\varepsilon=m_\varepsilon(\Psi_\varepsilon)(\Psi_y+\varepsilon)-1.
	\end{cases}
\end{equation}

Define the energy functional
\begin{equation*}
	\mathcal{E}_a(W):=\frac{1}{2}\int_\mathcal{R}\left(W_y^2+a(y)W_x^2\right)\ \d x\d y.
\end{equation*}
It follows from the coordinate transformation $y=h_\varepsilon(x,t)$ that 
\begin{equation*}
	\mathcal{E}_a(\Psi_\varepsilon)=\int_{\mathcal{C}_\varepsilon}\Phi(h_\varepsilon,\rho,\sigma)\ \d x\d t,
\end{equation*}
where
\begin{equation*}
	\Phi(s,\rho,\sigma):=\frac{1+a(s)\rho^2}{2\sigma}.
\end{equation*}
We consider the first variation of $\mathcal{E}_a$ at $h_\varepsilon$ along the direction $\eta_\varepsilon$, i.e., 
\begin{equation}\label{defiofA}
	\begin{aligned}
		A_\varepsilon:&=\frac{d}{ds}\Bigg|_{s=0}\int_{\mathcal{C}_\varepsilon}\Phi(h_\varepsilon+s\eta_\varepsilon,\partial_x(h_\varepsilon+s\eta_\varepsilon),\partial_t(h_\varepsilon+s\eta_\varepsilon))\ \d x\d t\\
		&=\int_{\mathcal{C}_\varepsilon}\left(\partial_s\Phi\eta_\varepsilon+\partial_\rho\Phi\partial_x\eta_\varepsilon+\partial_\sigma\Phi\partial_t\eta_\varepsilon\right)\ \d x\d t.
	\end{aligned}
\end{equation}
Note that if $h_\varepsilon$ is independent of $x$, then $A_\varepsilon$ is identically $0$. Hence the dependence of 
$x$ makes it possible that 
$A_\varepsilon$ is nonzero. More precisely, denote
\begin{equation}\label{D}
	D_\varepsilon=\frac{1}{2}\int_{\mathcal{C}_\varepsilon}\left(a(h_\varepsilon)+h_\varepsilon a'(h_\varepsilon)-a'(h_\varepsilon)H_\varepsilon\right)\frac{\rho^2}{\sigma}\ \d x\d t,
\end{equation}
then we have the following lemma.

\begin{lemma}\label{lem-con}
	For $\varepsilon\in(0,1)$,
	\begin{equation}\label{conofD}
		0\leq D_\varepsilon\leq -A_\varepsilon.
	\end{equation}
\end{lemma}
\begin{proof}
Direct computation shows that
\begin{equation}\label{coae}
	\begin{aligned}
		A_\varepsilon&=\int_{\mathcal{C}_\varepsilon}\left(\frac{a'(h_\varepsilon)\rho^2}{2\sigma}(H_\varepsilon-h_\varepsilon)+\frac{a(h_\varepsilon)\rho}{\sigma}(-\rho)-\frac{1+a(h_\varepsilon)\rho^2}{2\sigma^2}(m_\varepsilon-\sigma)\right)\ \d x\d t\\
		&=\frac{1}{2}\int_{\mathcal{C}_\varepsilon}\left(\frac{\sigma-m_\varepsilon}{\sigma^2}-(a(h_\varepsilon)+h_\varepsilon a'(h_\varepsilon)-a'(h_\varepsilon)H_\varepsilon)\frac{\rho^2}{\sigma}-\frac{a(h_\varepsilon)m_\varepsilon\rho^2}{\sigma^2}\right)\ \d x\d t\\
		&=\frac{1}{2}\int_{\mathcal{C}_\varepsilon}\left(\frac{\sigma-m_\varepsilon}{\sigma^2}-\frac{a(h_\varepsilon)m_\varepsilon\rho^2}{\sigma^2}\right)\ \d x\d t-D_\varepsilon.
	\end{aligned}
\end{equation}	
It follows from \eqref{asa} that $D_\varepsilon\geq0$ and the second term in \eqref{coae} is nonpositive. Hence, to derive \eqref{conofD},  we only need to prove that
\begin{equation*}
	\int_{\mathcal{C}_\varepsilon}\frac{\sigma-m_\varepsilon}{\sigma^2} \ \d x\d t\leq 0.
\end{equation*}
Using the definition of $\sigma$ and $m_\varepsilon$, we have
\begin{equation*}
	\begin{aligned}
			&\int_{\mathcal{C}_\varepsilon}\frac{\sigma-m_\varepsilon}{\sigma^2} \ \d x\d t\\
			&=
\int_{0}^{Q_\varepsilon}\int_{0}^{L}\frac{1}{\sigma(x,t)}\ \d x\d t-\int_{0}^{Q_\varepsilon}m_\varepsilon(t)\int_{0}^{L}\frac{1}{\sigma^2(x,t)}\ \d x\d t\\
			&\leq \int_{0}^{Q_\varepsilon}\int_{0}^{L}\frac{1}{\sigma(x,t)}\ \d x\d t-\int_{0}^{Q_\varepsilon}\frac{1}{L^2}\left(\int_{0}^{L}\sigma(x,t)\ \d x\right)\left(\int_{0}^{L}\frac{1}{\sigma(x,t)}\ \d x\right)^2\ \d t\\
			&=\int_{0}^{Q_\varepsilon}\left(\int_{0}^{L}\frac{1}{\sigma(x,t)}\ \d x\right)\left(1-\frac{1}{L^2}\left(\int_{0}^{L}\sigma(x,t)\ \d x\right)\left(\int_{0}^{L}\frac{1}{\sigma(x,t)}\ \d x\right)\right)\ \d t\leq 0.
	\end{aligned}
\end{equation*}
The proof of the lemma is therefore completed.
\end{proof}
\subsection{The first variation in physical coordinates}
We now use the momentum identity \eqref{key eq11} to express
$A_\varepsilon$ in the original $(x,y)$-coordinates.

\begin{proposition}\label{expofA}
	One has 
	\begin{equation*}
		A_\varepsilon=E_\varepsilon-R_\varepsilon,
	\end{equation*}
where
\begin{equation}\label{Evare}
	E_\varepsilon:=\int_{\mathcal{R}}(\widetilde{B}+\varepsilon\partial_y\Psi)\left(1-m_\varepsilon(\Psi_\varepsilon)(\Psi_y+\varepsilon)\right)\ \d x\d y,
\end{equation}
\begin{equation*}
	R_\varepsilon:=\varepsilon\int_{\mathcal{R}}a(y)m_\varepsilon(\Psi_\varepsilon)\Psi_x^2\ \d x\d y.
\end{equation*}
\end{proposition}
\begin{proof}
In \eqref{defiofA}, making the transformation $t=\Psi_\varepsilon(x,y)$, and we get
\begin{equation}\label{Ainxy}
	A_\varepsilon=\int_{\mathcal{R}}\left(-a(y)(\Psi_y+\varepsilon)\Psi_x\partial_x\xi_\varepsilon+\frac{a\Psi_x^2-(\Psi_y+\varepsilon)^2}{2}\partial_y\xi_\varepsilon+\frac{a'(y)}{2}\Psi_x^2\xi_\varepsilon\right)\ \d x\d y.
\end{equation}
On the other hand, multiplying $\xi_\varepsilon$ in \eqref{key eq11} and integation by part yields
\begin{equation}\label{intby}
	\int_{\mathcal{R}}\left(-a\Psi_y\Psi_x\partial_x\xi_\varepsilon+(a\Psi_x^2+P)\partial_y\xi_\varepsilon+\frac{a'}{2}\Psi_x^2\xi_\varepsilon\right)\ \d x\d y=0.
\end{equation}
Subtract \eqref{intby} from \eqref{Ainxy}. Recall that $\widetilde{B}=P+(\Psi_y^2+a\Psi_x^2)/2$, hence
\begin{equation*}
\begin{aligned}
		A_\varepsilon&=\int_{\mathcal{R}}\left(-\varepsilon a\Psi_x\partial_x\xi_\varepsilon-\left(\widetilde{B}+\varepsilon\Psi_y+\frac{\varepsilon^2}{2}\right)\partial_y\xi_\varepsilon\right)\ \d x\d y\\
&	=\int_{\mathcal{R}}\left(-\varepsilon a\Psi_x\partial_x\xi_\varepsilon-\left(\widetilde{B}+\varepsilon\Psi_y\right)\partial_y\xi_\varepsilon\right)\ \d x\d y,
\end{aligned}
\end{equation*}
where we have used the fact that the integral of $\partial_y\xi_\varepsilon$ is zero since $\xi_\varepsilon(x,0)=\xi_\varepsilon(x,Y)=0$. Finally, using \eqref{doxi}, the proof is finished.
\end{proof}
\subsection{The limit of the first variation}The two terms in Proposition \ref{expofA} decay for different reasons. The Bernoulli term depends on the uniform continuity of $\beta$. The other term uses the bounded primitive of $m_\varepsilon$.
\begin{lemma}\label{limit of A}
	As $\varepsilon\to 0$, one has $E_\varepsilon\to0$ and $R_\varepsilon\to 0$. In particular, $A_\varepsilon\to 0$.
\end{lemma}
Define
\begin{equation*}
	\omega_\beta(\delta)=\sup\left\{|\beta(s)-\beta(t)|:s,t\in[0,Q],|s-t|\leq \delta\right\}.
\end{equation*}
Making the transformation $y=h_\varepsilon(x,t)$ in \eqref{Evare} and using \eqref{funde}, we have
\begin{equation*}
\begin{aligned}
		E_\varepsilon&=\int_{\mathcal{C}_\varepsilon}\left[\beta(t-\varepsilon h_\varepsilon(x,t))+\varepsilon\Psi_y(x,h_\varepsilon(x,t))\right](\sigma-m_\varepsilon)\ \d x\d t\\
		&=:\int_{\mathcal{C}_\varepsilon}b_\varepsilon(x,t)(\sigma-m_\varepsilon)\ \d x\d t\\
		&=\int_{\mathcal{C}\varepsilon}(b_\varepsilon(x,t)-\langle b_\varepsilon(\cdot,t)\rangle)(\sigma-m_\varepsilon)\ \d x\d t.
\end{aligned}
\end{equation*}
We estimate $b_\varepsilon(x,t)-\langle b_\varepsilon(\cdot,t)\rangle$ as
\begin{equation*}
	|b_\varepsilon(x,t)-\langle b_\varepsilon(\cdot,t)\rangle|\leq \omega_\beta(\varepsilon Y)+2\varepsilon\Vert\Psi_y\Vert_\infty.
\end{equation*}
Thus, as $\varepsilon\to 0$
\begin{equation*}
	|E_\varepsilon|\leq(\omega_\beta(\varepsilon Y)+2\varepsilon\Vert\Psi_y\Vert_\infty)\int_{\mathcal{C}\varepsilon}(\sigma+m_\varepsilon)\ \d x\d t\leq 2LY(\omega_\beta(\varepsilon Y)+2\varepsilon\Vert\Psi_y\Vert_\infty)\to 0.
\end{equation*}

Next we estimate $R_\varepsilon$. For any cutoff function $\chi\in C^\infty_c(\mathcal{R})$ with $0\leq\chi\leq 1$. Using $\partial_x\Psi_\varepsilon=\Psi_x$, integrate by parts yields
\begin{equation*}
	\begin{aligned}
			\left|\varepsilon\int_{\mathcal{R}}\chi a(y)m_\varepsilon(\Psi_\varepsilon)\Psi_x^2\  \d x\d y\right|&=
	\left|	\varepsilon\int_{\mathcal{R}}\chi a(y)\Psi_x\partial_x(H_\varepsilon(\Psi_\varepsilon))\ \d x\d y\right|\\
		&=\left|-\varepsilon\int_{\mathcal{R}}H_\varepsilon(\Psi_\varepsilon)\partial_x(\chi a(y)\Psi_x)\ \d x\d y\right|\\
		&\leq C_{\chi}\varepsilon,
	\end{aligned}
\end{equation*}
where $C_{\chi}:=Y\int_{\mathcal{R}}\left|\partial_x(\chi a(y)\Psi_x)\right|\ \d x\d y<\infty$. Hence we have
\begin{equation*}
	0\leq R_\varepsilon\leq C_{\chi}\varepsilon+\int_{\mathcal{R}}(1-\chi)a(y)\Psi_x^2\ \d x\d y,
\end{equation*}
where we use the fact that $\varepsilon m_\varepsilon\leq 1$. For the second term of the RHS,  one can choose a $\chi$ with $\mathcal{L}^2(supp(1-\chi))$ small enough such that $\int_{\mathcal{R}}(1-\chi)a(y)\Psi_x^2\ \d x\d y<\varepsilon$ since $a\Psi_x^2\in L^1(\mathcal{R})$, which implies that as $\varepsilon\to 0$, $R_\varepsilon\to0$. The proof of the lemma is thus completed.
\subsection{Proof of Theorem \ref{abstract}}
Lemma \ref{lem-con} and Lemma \ref{limit of A} imply $D_\varepsilon\to 0$ as $\varepsilon\to 0$. Making the transformation $t=\Psi_\varepsilon(x,y)$ in
\eqref{D} and using the fact $H_\varepsilon(t)\geq t/M$ yield
\begin{equation}\label{fina}
	\begin{aligned}
		D_\varepsilon&=\frac{1}{2}\int_{\mathcal{R}}\left(a(y)+ya'(y)-a'(y)H_\varepsilon(\Psi_\varepsilon(x,y))\right)\Psi_x^2\ \d x\d y\\
		&\geq\frac{1}{2}\int_{\mathcal{R}}c(x,y)\Psi_x^2\ \d x\d y,
	\end{aligned}
\end{equation}
where $$c(x,y)=a(y)+ya'(y)-\frac{a'(y)\Psi(x,y)}{M}\geq 0.$$ Letting $\varepsilon\to 0$ in \eqref{fina}, we obtain $c(x,y)\Psi^2_x(x,y)=0$ in $\mathcal{R}$. At a point where $\Psi>0$, either $a'=0$, in which case $c(x,y)=a(y)>0$, or $a'<0$, in which case $c(x,y)\geq -a'(y)\Psi(x,y)/M>0$. Hence $\Psi_x=0$ on $\left\{\Psi>0\right\}$. On $\left\{\Psi=0\right\}$, $\Psi$ attains minimal and hence $\Psi_x=0$. Therefore $\Psi_x\equiv0$ in $\mathcal{R}$. Proposition \ref{prop111} already proved $a'G^2=0$, hence the proof of the Theorem \ref{abstract} is completed.\qed
\section{The planar case}
We now prove Theorem \ref{thm1} by taking $a = 1$ and $G = 0$ in Theorem \ref{abstract}. The stream function
and the differential identities follow directly from Euler equations. The point that requires care is the boundary regularity of B: unlike Theorem 1.7, the planar theorem assumes no boundary value for $p$. We
obtain the needed extension from the equations before applying Theorem \ref{abstract}.

Throughout this section, we assume that the hypotheses of Theorem~\ref{thm1} are satisfied. We will denote $\Omega:=\Omega_{l,h}$.
\subsection{The stream function and kinetic energy}
	Since $\nabla\cdot\mathbf{v}=0$ and $\Omega$ is simply connected, there exists $\psi\in C^2(\Omega)$ such that
	\begin{equation}\label{ste}
		\partial_x\psi=-v_2,\quad \partial_y\psi=v_1\geq 0.
	\end{equation}
	The assumption that  $\mathbf{v}\in C(\overline{\Omega})$ implies that $\psi\in C^2(\Omega)\cap C^1(\overline{\Omega})$. The condition $v_2=0$ on the horizontal sides shows that $\psi$ is constant there. Up to adding a constant, we assume that
	\begin{equation}\label{boundaryofpsi}
		\psi(x,0)=0,\quad \psi(x,h)=Q.
	\end{equation}
	Since $\psi_y\geq0$, one has $Q\geq0$. If $Q=0$, then $v_1\equiv0$, and incompressibility together with the boundary condition \eqref{shbc} implies that $v_2\equiv0$. Hence we assume $Q>0$.
	
Let $K=1/2|\mathbf{v}|^2$. For $0\leq x\leq l$ and $0\leq t\leq Q$, define
\begin{equation*}
	I_t(x):=\left\{y\in[0,h]:\psi(x,y)=t\right\}.
\end{equation*}
It is clear that $I_t(x)$ is a  nonempty closed interval or a single point since $\psi_y\geq 0$.
\begin{lemma}\label{klem}
	There exists $k\in C([0,l]\times[0,Q])$ such that
	\begin{equation*}
		K(x,y)=k(x,\psi(x,y))\quad\text{for all }(x,y)\in\overline{\Omega}.
	\end{equation*}
\end{lemma}
\begin{proof}
We claim that $K(x,\cdot)$ is constant on $I_t(x)$. In fact, we only need to deal with the case that $I_t(x)=[\alpha,\beta]$ with $\alpha<\beta$. For $ y\in (\alpha,\beta)$, $v_1(x,y)=\psi _y(x,y)=0$. If $x\in(0,l)$, then $(x,y)$ is an interior minimum of $v_1$ in $\Omega$, which implies that $\partial_x v_1=0$. Incompressibility forces $\partial_yv_2=0$, then $K(x,y)=\frac{1}{2}v_2^2$ is a constant in $I_t(x)$. If $x=0,\text{or }l$, we have $v_2(x,y)=0$ for $y\in(\alpha,\beta)$ by \eqref{shbc}, hence $K\equiv0$ in $I_t(x)$. 

For $(x,t)\in[0,l]\times [0,Q]$, define  $k(x,t)=K(x,y)$ for any $y\in I_t(x)$. Taking any $(x_n,t_n)\to (x,t)\in [0,l]\times[0,Q]$ and $y_n\in I_{t_n}(x_n)$, every subsequence of $\left\{y_n\right\}$ has a subsequence(still denoted by $\left\{y_n\right\}$) converging to some $y\in I_t(x)$, then as $n\to\infty$,
\begin{equation*}
	k(x_n,t_n)=K(x_n,y_n)\to K(x,y)=k(x,t),
\end{equation*} 
this limit does not depend on the choice of subsequence, and hence $k\in C([0,l]\times[0,Q])$. The proof of the lemma is therefore completed.
\end{proof}
\subsection{Continuous extension of the Bernoulli function}In this section, we aim to prove that the Bernoulli function can be extended continuously to the boundary even under the assumption  that $p\in C^1(\Omega)$.

Define the Bernoulli function $B:=p+|\mathbf{v}|^2/2$. The Euler equation \eqref{2deuler} implies
\begin{equation}\label{nablab}
	\nabla B=(\Delta\psi)\nabla\psi\quad\text{in }\Omega.
\end{equation}
We shall also use the vertical momentum equation in divergence form
\begin{equation}\label{vertical}
	\partial_x(v_1v_2)+\partial_y(v^2_2+p)=0.
\end{equation}
\begin{proposition}\label{conex}
	There exists a function $\beta\in C([0,Q])$ such that 
	\begin{equation}\label{bfrela}
		B(x,y)=\beta(\psi(x,y))\quad\text{in }\Omega.
	\end{equation}
Consequently, $B$ and $p$ have continuous extensions to $\overline{\Omega}$.
\end{proposition}
\begin{proof}
Let $t\in(0,Q)$  be a regular value of $\psi$. Similar to the proof of Lemma \ref{connect}, by using $\psi_y\geq0$ and the boundary values \eqref{boundaryofpsi}, we conclude that the level set $\left\{(x,y)\in\Omega:\psi(x,y)=t\right\}$ is connected. \eqref{nablab} then implies that $B$ is constant on this level set.

For any $x\in (0,l)$. For $t\in(0,Q)$, define $\beta_x(t)=B(x,y)$ for any $y\in I_t(x)$. $\beta_x$ is well defined since $B_y=(\Delta\psi)\psi_y=0$ on $I^\circ_t(x)$. It follows from $B\in C(\Omega)$ that $\beta_x\in C(0,Q)$. Next, we claim that $\beta_{x_1}=\beta_{x_2}$ for any $x_1,x_2\in(0,l)$. In fact, for $t\in(0,Q)$ being a regular value of $\psi$, taking any $y_1\in I_t(x_1)$ and $y_2\in I_t(x_2)$, we have $(x_1,y_1),(x_2,y_2)\in\left\{\psi=t\right\}$, and hence 
\begin{equation*}
	\beta_{x_1}(t)=B(x_1,y_1)=B(x_2,y_2)=\beta_{x_2}(t),
\end{equation*}
from the fact proven in the first paragraph. Note that regular values are dense in $(0,Q)$ and hence $\beta_{x_1}=\beta_{x_2}$ in $(0,Q)$. Denote $\beta(t):=\beta_x(t)$ for any $x\in(0,l)$ and $t\in(0,Q)$, then in $\left\{0<\psi<Q\right\}$, we have
\begin{equation*}
B(x,y)=\beta_x(\psi(x,y))=\beta(\psi(x,y)).
\end{equation*}
Next, we find a continuous representation for $\beta$. Take any $\zeta\in C^1_c(0,Q)$. Using $\psi_x=-v_2$ and $\psi_y=v_1$, we have
\begin{equation}\label{compu}
	(v_1v_2,v_2^2+p)\cdot\nabla[\zeta(\psi)]=v_1p\zeta'(\psi).
\end{equation}
Choose $0\leq\chi_\delta\leq 1$ in $C^\infty_c(0,l)$ such that $\chi_\delta\equiv1$ on $(2\delta,l-2\delta)$ and $\Vert\chi_\delta'\Vert_{L^1}\leq C$ for some constant indenpendent of $\delta$. Testing \eqref{vertical} by $\chi_\delta\zeta(\psi)$ yields
\begin{equation*}
		\int_\Omega\chi_\delta v_1p\zeta'(\psi)\ \d x\d y=-\int_\Omega\chi_\delta'v_1v_2\zeta(\psi)\d x\d y
		=O\left(\sup_{x\in(\delta,2\delta)\cup(l-2\delta,l-\delta),y\in[0,h]}|v_2|\right).
\end{equation*}
Letting $\delta\to 0$, it follows from dominated convergence theorem and $v_2=0$ on $x=0,l$ that
\begin{equation}\label{key}
	\int_\Omega v_1p~\zeta'(\psi)\ \d x\d y=0.
\end{equation}
For any $x\in(0,l)$ and $t\in(0,Q)$, define
\begin{equation*}
	f_x(t)=(\beta(t)-k(x,t))\zeta'(t).
\end{equation*}
It is clear that $f_x\in C([0,Q])$ and
\begin{equation*}
	f_x(\psi(x,y))=p(x,y)\zeta'(\psi(x,y))\quad\text{in }\Omega.
\end{equation*}
Denote $F_x(t)=\int_{0}^{t}f_x(s)\ \d s$, then
\begin{equation*}
	\frac{d}{dy}F_x(\psi(x,y))=f_x(\psi(x,y))\psi_y(x,y).
\end{equation*}
Hence 
\begin{equation*}
\begin{aligned}
		\int_\Omega v_1p\ \zeta'(\psi(x,y))\ \d x\d y&=\int_{0}^{l}\int_{0}^{h}f_x(\psi(x,y))\psi_y(x,y)\ \d y\d x\\
		&=\int_{0}^{l}F_x(\psi(x,h))-F_x(\psi(x,0))\ \d x\\
		&=\int_{0}^{l}\int_{0}^{Q}(\beta(t)-k(x,t))\zeta'(t)\ \d t\d x\\
		&=l\int_{0}^{Q}\left(\beta(t)-\frac{1}{l}\int_{0}^{l}k(x,t)\ \d x\right)\zeta'(t)\ \d t,
\end{aligned}
\end{equation*}
which implies that there exists a constant $c$ such that $$\beta(t)=\frac{1}{l}\int_{0}^{l}k(x,t)\ \d x+c\in C[0,Q].$$

It remains to check \eqref{bfrela} on the set $\left\{\psi=0\right\}$ and $\left\{\psi=Q\right\}$. For any $(x,y)\in\left\{\psi=0\right\}$, denote $I_0(x)=[0,b]$, Then $0<b<h$. Taking $y_n$ such that $0<\psi(x,y_n)<Q$ and $y_n\to b$. Since $(x,y_n)\in \left\{0<\psi<Q\right\}$, we have
\begin{equation*}
	B(x,y_n)=\beta(\psi(x,y_n)).
\end{equation*}
Letting $n\to\infty$, we get $B(x,b)=\beta(0)$, which also implies that $B(x,y)=\beta(0)=\beta(\psi(x,y))$, since $B(x,\cdot)$ is constant on $I_0(x)$. The case of $\psi(x,y)=Q$ is identical. The proof of the Proposition is hence completed.
\end{proof}

\subsection{Proof of Theorem \ref{thm1}}
Applying Theorem \ref{abstract} on $\mathcal{R}=\Omega$ for $L=l$, $Y=H$, $a(y)\equiv 1$, $\Psi=\psi$ and $G\equiv0$. Using $B=p+1/2|\mathbf{v}|^2$, with the continuous extension obtained from Proposition \ref{conex}. The boundary condition follows from \eqref{ste} and \eqref{boundaryofpsi}. The differential system \eqref{dsys} follows directly from the Euler equation. 

Hence the assumptions of Theorem \ref{abstract} are satisfied and hence we have $\psi_x\equiv0$ and $v_2\equiv0$. Incompressibility deduces $\partial_x v_1\equiv0$. Thus $\mathbf{v}(x,y)=(U(y),0)$ for some $U\in C^1(0,h)\cap C([0,h])$. The proof of Theorem \ref{thm1} is thus completed.\qed
\section{The 3D case}
In this section, we apply Theorem \ref{abstract} to prove  Theorem \ref{thm2}. From now on, we assume the assumptions and notation of Theorem \ref{thm2}.
\subsection{The stream function}
Note that any continuous axisymmetric vector field  has zero horizontal component at the axis. Hence $v^r(0,z)=v^\theta(0,z)=0$ for $z\in[0,L]$. Define the steam funtion $\psi(r,z)=\int_{0}^{r}sv^z(s,z)\ \d s$ and $\Gamma(r,z)=rv^\theta(r,z)$. Direct computation yields
\begin{equation}\label{dsteam}
	\psi_r=rv^z,\quad\psi_z=-rv^r.
\end{equation}

 Denote $Y=R^2/2$, $\mathcal{R}=(0,L)\times(0,Y)$. Define
$\Psi(x,y)=\psi(r,z)$, $G(x,y)=\Gamma(r,z)$ and $a(y)=1/(2y)$. We also use the same notation $B$ for the Bernoulli function $p+1/2|v|^2$ after this change of variables. Equaitons \eqref{dsteam} thus becomes 
\begin{equation}\label{chandst}
	\Psi_y=v^z\geq0,\quad\Psi_x=-rv^r.
\end{equation}
In this setting, we have $\sqrt{a(y)}\Psi_x=-v^r$ and $\sqrt{a(y)}G=v^\theta$ and hence the requirements on continuous extensions in Theorem \ref{abstract} are satisfied..
\subsection{Verification of the differential system} The $\theta$ component of the Euler equation \eqref{3deuler} is 
\begin{equation*}
	v^r\partial_rv^\theta+v^z\partial_zv^\theta+\frac{v^rv^\theta}{r}=0,
\end{equation*}
Multiplying by $r$ yields
\begin{equation*}
	v^r\Gamma_r+v^z\Gamma_z=0.
\end{equation*}
Using \eqref{chandst} and the definition of $G$, we have
\begin{equation*}
	\Psi_yG_x-\Psi_xG_y=0.
\end{equation*}
Denote $\omega^\theta=\partial_zv^r-\partial_rv^z$, \eqref{3deuler} implies 
\begin{equation}\label{nabbbb}
	B_r=-v^z\omega^\theta+\frac{\Gamma\Gamma_r}{r^2},\quad B_z=v^r\omega^\theta+\frac{\Gamma\Gamma_z}{r^2}.
\end{equation}
On the other hand, direct computation yields
\begin{equation}\label{lpsi}
	\mathcal{L}_a\Psi=-\frac{\omega^\theta}{r}.
\end{equation}
Combining \eqref{nabbbb} and \eqref{lpsi}, we get
\begin{equation*}
	\nabla B=(\mathcal{L}_a\Psi)\nabla\Psi+a(y)G\nabla G.
\end{equation*}
This verifies the differential system in Theorem \ref{abstract}.
\subsection{Proof of Theorem \ref{thm2}}The preceding subsections verify all assumptions of Theorem \ref{abstract} with $a(y)=1/(2y)$. It is easy to check that $a'<0$ and $a+ya'=0$. Theorem \ref{abstract} thus implies $\Psi_x\equiv0$ and $G\equiv0$. Hence $v^r=v^\theta\equiv0$ and incompressibility reduces to $\partial_zv^z\equiv0$, and then $\mathbf{v}(r,z)=V(r)e_z$ for some function $V\in C^1([0,R))\cap C([0,R])$.
\section{The existence of non-shear flow with nonvanishing swirl}\label{s5}
In this section, we give an example showing why assumption \eqref{vos} cannot be dropped in Theorem \ref{thm2}. Let $J_0$ and $J_1$ be the Bessel functions of the first kind, and denote by $j_{1,1}$ the first positive zero of $J_1$; see \cite{Watson1944}.
\begin{proposition}\label{swirlexample}
	For any $R,L,U_0>0$, there exists a smooth axisymmetric flow $(\mathbf{v},p)$ solving \eqref{3deuler} in $\mathcal{C}_{R,L}$ such that
	\begin{equation*}
		v^z>0,\quad v^r(R,z)=0\text{ and }v^r(r,0)=v^r(r,L)=0.
	\end{equation*}
	Moreover, $\mathbf{v}(r,0)=\mathbf{v}(r,L)$ for $0\leq r\leq R$, but $v^r\not\equiv0$ in $\mathcal{C}_{R,L}$. For every $z\in[0,L]$, the function $v^\theta(\cdot,z)$ is not identically zero.
\end{proposition}
\begin{proof}
	Set
	\begin{equation}\label{besselparameters}
		\mu=\frac{j_{1,1}}{R},\quad
		\kappa=\frac{2\pi}{L}\text{ and }
		\lambda=\sqrt{\mu^2+\kappa^2}.
	\end{equation}
	For a nonzero constant $\varepsilon$, define
	\begin{equation}\label{besselpsi}
		\psi(r,z)=\frac{U_0}{2}r^2+\varepsilon rJ_1(\mu r)\cos(\kappa z),
		\quad \Gamma(r,z)=\lambda\psi(r,z),
	\end{equation}
	and
	\begin{equation*}
		v^r=-\frac{\psi_z}{r},\quad
		v^\theta=\frac{\Gamma}{r},\quad
		v^z=\frac{\psi_r}{r}.
	\end{equation*}
	It follows directly that $\nabla\cdot\mathbf{v}=0$. Using the identity
	\[
	\frac{\d}{\d r}\bigl(rJ_1(\mu r)\bigr)=\mu rJ_0(\mu r),
	\]
	we have
	\begin{equation}\label{constructvelocity}
		\begin{cases}
			v^r(r,z)=\varepsilon\kappa J_1(\mu r)\sin(\kappa z),\\
			v^\theta(r,z)=\lambda\left(\dfrac{U_0}{2}r+
			\varepsilon J_1(\mu r)\cos(\kappa z)\right),\\
			v^z(r,z)=U_0+\varepsilon\mu J_0(\mu r)\cos(\kappa z).
		\end{cases}
	\end{equation}
	
	Denote
	\[
	M_0=\max_{0\leq s\leq j_{1,1}}|J_0(s)|.
	\]
	Choosing $0<|\varepsilon|<U_0/(\mu M_0)$, we obtain
	\[
	v^z(r,z)\geq U_0-|\varepsilon|\mu M_0>0.
	\]
	Since $J_1(\mu R)=0$ and $\sin(\kappa z)=0$ at $z=0,L$, the radial boundary conditions follow from \eqref{constructvelocity}. At $z=0,L$, we also have $\cos(\kappa z)=1$. Thus
	\begin{equation*}
			\mathbf{v}(r,0)=\mathbf{v}(r,L)
			=\lambda\left(\frac{U_0}{2}r+\varepsilon J_1(\mu r)\right)\mathbf{e}_\theta+\left(U_0+\varepsilon\mu J_0(\mu r)\right)\mathbf{e}_z.
	\end{equation*}
	
	We next verify the momentum equation. Denote
	\[
	\Delta^*=\partial_{rr}-\frac{1}{r}\partial_r+\partial_{zz},
	\quad c=\frac{\lambda^2U_0}{2}.
	\]
	The Bessel equation implies
	\[
	\left(\partial_{rr}-\frac{1}{r}\partial_r\right)
	\bigl(rJ_1(\mu r)\bigr)=-\mu^2rJ_1(\mu r).
	\]
	It follows from \eqref{besselparameters} and \eqref{besselpsi} that
	\begin{equation}\label{besselstreamidentity}
		\Delta^*\psi=cr^2-\lambda^2\psi.
	\end{equation}
	Let $\boldsymbol{\omega}=\nabla\times\mathbf{v}$. Direct computation yields
	\begin{equation*}
		\omega^r=-\partial_zv^\theta=\lambda v^r,\quad
		\omega^z=\frac{1}{r}\partial_r(rv^\theta)=\lambda v^z,
	\end{equation*}
	and
	\begin{equation*}
		\omega^\theta=\partial_zv^r-\partial_rv^z
		=-\frac{\Delta^*\psi}{r}
		=\lambda v^\theta-cr.
	\end{equation*}
	Hence
	\[
	\boldsymbol{\omega}=\lambda\mathbf{v}-cr\mathbf{e}_\theta.
	\]
	Using $\psi_r=rv^z$ and $\psi_z=-rv^r$, we obtain
	\begin{equation*}
		\mathbf{v}\times\boldsymbol{\omega}
		=-cr(\mathbf{v}\times\mathbf{e}_\theta)
		=c(rv^z\mathbf{e}_r-rv^r\mathbf{e}_z)
		=c\nabla\psi.
	\end{equation*}
	For any constant $B_0$, define
	\[
	B=B_0+c\psi,\quad p=B-\frac{|\mathbf{v}|^2}{2}.
	\]
	Then $\nabla B=\mathbf{v}\times\boldsymbol{\omega}$. The identity
	\[
	(\mathbf{v}\cdot\nabla)\mathbf{v}
	=\nabla\left(\frac{|\mathbf{v}|^2}{2}\right)
	-\mathbf{v}\times\boldsymbol{\omega}
	\]
	implies the Euler equation. 
	
	Finally, \eqref{constructvelocity} implies
	\[
	v^r(r,L/4)=\varepsilon\kappa J_1(\mu r)\not\equiv0,
	\quad
	v^\theta(R,z)=\frac{\lambda U_0R}{2}>0.
	\]
	By continuity, on each horizontal section the swirl is nonzero at interior points sufficiently close to the lateral wall. Hence assumption \eqref{vos} does not hold, and the constructed flow is not a shear flow. The proof of the proposition is completed.
\end{proof}

\section*{Acknowledgements}
D. Cao was supported by National Key R \& D Program (2023YFA1010001) and NNSF of China (grant No. 12371212). B. Fan was supported by NSFC of China (Grant No. 12601385) and CPSF of China (Grant No. 2026M793393). W. Zhan was supported by NNSF of China (Grant No. 12571126).
\section*{Declarations}

\noindent\textbf{Data availability.}
No data were generated or analyzed in this study.

\medskip

\noindent\textbf{Conflict of interest.}
The authors declare no conflicts of interest.

\medskip
\noindent\textbf{Use of AI.}
The research problems addressed in this paper were primarily proposed by the authors, who also developed the initial proofs of the main results. ChatGPT 6.0 Sol (OpenAI) were subsequently used in interactive discussions to help simplify, refine, and improve the proof arguments, as well as to assist with language editing and polishing. The authors were responsible for the overall content and organization of the article and take full responsibility for its mathematical correctness and all of its contents.

\end{document}